\pdfoutput=1
\documentclass[11pt]{article}
\usepackage[T1]{fontenc}
\usepackage{lmodern,microtype}
\usepackage[margin=1in]{geometry}
\usepackage{amsmath,amssymb,amsthm,booktabs}
\usepackage{xcolor,tikz,caption}
\usepackage[colorlinks=true,linkcolor=blue!45!black,citecolor=blue!45!black,urlcolor=blue!45!black]{hyperref}
\hypersetup{pdftitle={The Resonance Arrangement in Dimensions Ten and Eleven},pdfauthor={Vardan Grigoryants}}

\newtheorem{theorem}{Theorem}
\newtheorem{lemma}[theorem]{Lemma}
\newcommand{\F}{\mathbb F}

\newcommand{\A}{\mathcal R}
\DeclareMathOperator{\rank}{rank}

\title{The Resonance Arrangement in Dimensions Ten and Eleven}
\newcommand{\Q}{\mathbb Q}
\newcommand{\St}[2]{\left\{\begin{matrix}#1\\#2\end{matrix}\right\}}
\DeclareMathOperator{\spanof}{span}
\newtheorem{corollary}[theorem]{Corollary}
\author{Vardan Grigoryants\\[3pt]\small Yerevan, Armenia\\\small Corresponding author: \href{mailto:grig.var@gmail.com}{\texttt{grig.var@gmail.com}}}
\date{}

\begin{document}
\maketitle

\begin{abstract}
I compute the characteristic polynomials of the resonance arrangements in
dimensions ten and eleven. Their chamber counts, equivalently the numbers
of vertices of the White Whale zonotopes, are
\(36{,}057{,}925{,}982{,}575{,}783{,}792\) and
\(2{,}658{,}575{,}838{,}185{,}420{,}164{,}312{,}512\), respectively.
In dimension ten I interpolate the polynomial from counts of
zero-sum-free lists over finite fields. For dimension eleven I realize
the resonance arrangement by restricting the threshold arrangement to
one of its hyperplanes. In the matroid of threshold normals this amounts
to contracting a marked atom. I compute the higher coefficients by
summing over chains of flats containing the mark.
Applied in dimension ten, this method independently recovers the five
coefficients of ranks six through ten. I also determine the fifth
unsigned Whitney number in every dimension. Two enumerations of
five-dimensional binary supports give all 27 coefficients in its
Stirling expansion. The resulting formula supplies the rank-five input
in dimension eleven and gives the third asymptotic term \((23/72)20^n\).
\end{abstract}


\medskip
\noindent\textbf{Acknowledgments.} I thank Synopsys for providing computing resources.

\section{Vertices, chambers, and coefficients}

Let \(V_n=\{0,1\}^n\setminus\{0\}\). The White Whale is the Minkowski sum
\(Z_n=\sum_{a\in V_n}[0,a]\), and the resonance arrangement \(\A_n\)
consists of the hyperplanes \(H_a=\{x:a\cdot x=0\}\) for \(a\in V_n\).
For \(x\) outside these hyperplanes, the unique maximizer of \(x\) on
\(Z_n\) is the sum of the endpoints \(a\) with \(a\cdot x>0\).
This vertex depends only on the chamber containing \(x\). In a different
chamber at least one endpoint changes, and each change strictly lowers
the value of the original functional. Every vertex occurs because its
full-dimensional normal cone contains such a generic \(x\). Thus the
vertices of \(Z_n\) correspond bijectively to the chambers of \(\A_n\).
Deza, Hao, and Pournin generated the vertices up to symmetry through
dimension nine \cite{whale}. Kamiya, Takemura, and Terao gave the
characteristic polynomials through dimension seven
\cite[Lemma~5.3 and Remark~5.4]{kamiya}. Chroman and Singhal
\cite[Theorem~1.3]{chroman} computed the dimension-eight and dimension-nine
polynomials. Brysiewicz, Eble, and K\"uhne independently obtained both
polynomials \cite[\S6.3, Table~4]{bek}.

Write the characteristic polynomial as
\(\chi_n(q)=\sum_{j=0}^n(-1)^j b_j(\A_n)q^{n-j}\), where \(b_j(\A_n)\)
is the unsigned Whitney number of the first kind at rank \(j\).
Set \(b_j=0\) for \(j>n\). By Zaslavsky's formula, the chamber count is
\(R(n)=(-1)^n\chi_n(-1)=\sum_{j=0}^n b_j(\A_n)\) \cite{zaslavsky}.
Table~\ref{tab:chambers} gives these counts through dimension eleven.

\begin{theorem}\label{thm:main}
The ten-dimensional resonance arrangement has characteristic polynomial
\begin{align*}
\chi_{10}(q)={}&q^{10}-1{,}023q^9+494{,}252q^8-146{,}701{,}445q^7\\
 &+29{,}305{,}672{,}220q^6-4{,}069{,}629{,}234{,}363q^5\\
 &+391{,}868{,}440{,}890{,}003q^4-25{,}202{,}701{,}439{,}855{,}555q^3\\
 &+983{,}892{,}214{,}656{,}859{,}310q^2-18{,}003{,}756{,}220{,}072{,}099{,}510q\\
 &+17{,}044{,}678{,}878{,}883{,}976{,}110.
\end{align*}
In particular, \(R(10)=36{,}057{,}925{,}982{,}575{,}783{,}792\).
\end{theorem}

\begin{theorem}\label{thm:eleven}
The eleven-dimensional resonance arrangement has characteristic polynomial
\begin{align*}
\chi_{11}(q)={}&q^{11}-2{,}047q^{10}+2{,}007{,}555q^9-1{,}233{,}110{,}769q^8\\
 &+522{,}832{,}638{,}845q^7-159{,}393{,}447{,}216{,}674q^6\\
 &+35{,}316{,}830{,}041{,}947{,}300q^5-5{,}610{,}175{,}939{,}285{,}185{,}246q^4\\
 &+611{,}454{,}263{,}062{,}634{,}674{,}760q^3-41{,}351{,}593{,}384{,}283{,}023{,}935{,}731q^2\\
 &+1{,}328{,}676{,}429{,}512{,}294{,}570{,}887{,}795q\\
 &-1{,}287{,}930{,}715{,}373{,}093{,}092{,}705{,}789.
\end{align*}
In particular, \(R(11)=2{,}658{,}575{,}838{,}185{,}420{,}164{,}312{,}512\).
\end{theorem}

\begin{table}[tbp]
\centering
\caption{Chambers of the resonance arrangement, equivalently vertices of
the White Whale. In dimension one the origin separates the line into two
chambers. The entries for dimensions two through nine are tabulated by
Deza, Hao, and Pournin \cite[Table~1]{whale}. The last two entries are
from Theorems~\ref{thm:main} and~\ref{thm:eleven}.}
\label{tab:chambers}
\begin{tabular}{@{}r@{\qquad}r@{}}
\toprule
Dimension \(n\) & Chamber count \(R(n)\) \\
\midrule
1 & 2 \\
2 & 6 \\
3 & 32 \\
4 & 370 \\
5 & 11{,}292 \\
6 & 1{,}066{,}044 \\
7 & 347{,}326{,}352 \\
8 & 419{,}172{,}756{,}930 \\
9 & 1{,}955{,}230{,}985{,}997{,}140 \\
\addlinespace[.3em]
10 & 36{,}057{,}925{,}982{,}575{,}783{,}792 \\
11 & 2{,}658{,}575{,}838{,}185{,}420{,}164{,}312{,}512 \\
\bottomrule
\end{tabular}
\end{table}

Dimension ten admits two different computations. Following the finite-field
approach of Chroman and Singhal \cite[\S\S2--3]{chroman}, I count points
in the complement over seven finite fields. Five values determine the
polynomial once its leading coefficients and its root at one are known.
The two other values test the result
(Section~\ref{sec:field}).
In dimension eleven I count flats with their M\"obius weights.
Marking an atom of the threshold matroid identifies the relevant flats
with flats in its contraction. Averaging over the choice of mark makes it
possible to use the coordinate symmetries of the threshold arrangement
(Section~\ref{sec:marked}). The marked computation gives ranks six through
ten in each dimension. It uses formulas for ranks zero through five, and
in dimension eleven the root at one fixes the constant term. A second
calculation of that term uses the sizes and weights of the coatoms.

K\"uhne proved that for each fixed \(d\), the numbers \(b_d(\A_n)\) have
a finite expansion in Stirling numbers of the second kind
\cite[Theorem~1.4]{kuhne}. Chroman and Singhal determined this expansion
at rank four \cite[Theorem~1.4]{chroman}. At rank five,
Theorem~\ref{thm:rankfive} determines all 27 coefficients. Its finite
sum over powers of integers recovers the two leading terms of Zuev
and Bludov \cite[Theorem~22]{zuev} and gives the next term,
\((23/72)20^n\), with remainder \(O(18^n)\). The calculation uses only
the five-dimensional cube and can therefore also check the coefficient
of \(q^5\) in Theorem~\ref{thm:main} independently of the field counts.
Section~\ref{sec:teaching} applies the chamber count to the specification
of Boolean threshold functions.

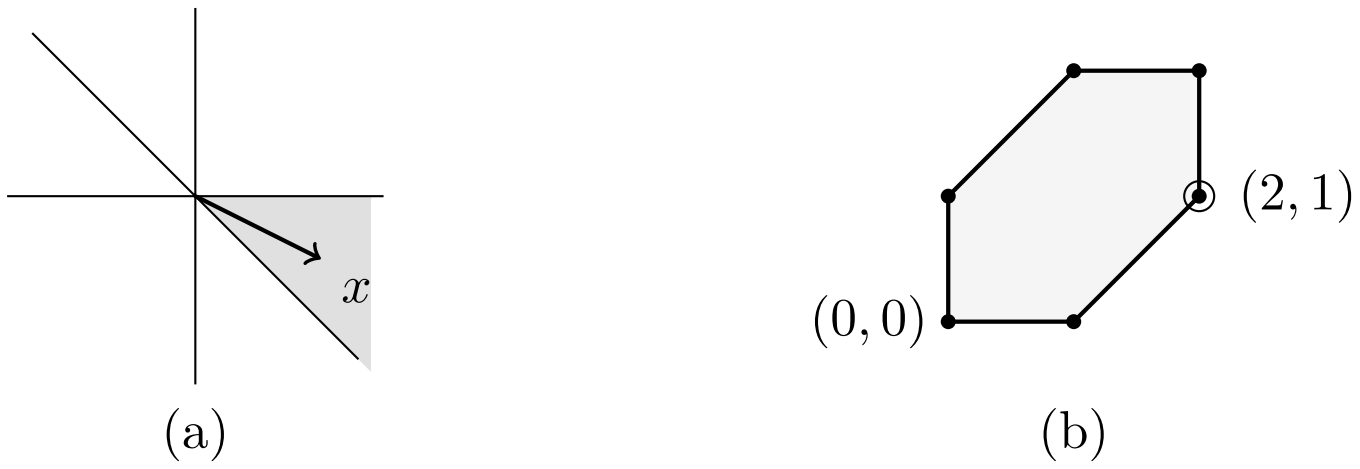
\begin{figure}[htbp]
\centering
\begin{tikzpicture}[scale=.83, every node/.style={font=\small}]
\begin{scope}
  \fill[black!12] (0,0)--(1.4,0)--(1.4,-1.4)--cycle;
  \draw (-1.5,0)--(1.5,0) (0,-1.5)--(0,1.5) (-1.3,1.3)--(1.3,-1.3);
  \draw[->,thick] (0,0)--(1,-.5);
  \node[below right] at (1,-.5) {\(x\)};
  \node at (0,-1.9) {(a)};
\end{scope}
\begin{scope}[shift={(6,-1)}]
  \draw[thick,fill=black!4] (0,0)--(1,0)--(2,1)--(2,2)--(1,2)--(0,1)--cycle;
  \foreach \u/\v in {0/0,1/0,2/1,2/2,1/2,0/1}
     \fill (\u,\v) circle (1.7pt);
  \draw (2,1) circle (3.4pt);
  \node[right] at (2.15,1) {\((2,1)\)};
  \node[left] at (0,0) {\((0,0)\)};
  \node at (1,-.9) {(b)};
\end{scope}
\end{tikzpicture}
\caption{(a) The three walls in the plane of linear functionals and the direction
\(x=(1,-1/2)\) in the shaded chamber. (b) The corresponding zonotope.
Every direction inside that chamber exposes the circled vertex \((2,1)\).
The drawing uses TikZ code prepared with OpenAI Codex from the explicit coordinates.}
\label{fig:hexagon}
\end{figure}

Already in dimension two the three segments in directions
\((1,0),(0,1),(1,1)\) generate a hexagon (Figure~\ref{fig:hexagon}).
The direction \(x=(1,-1/2)\) selects the first and third generators,
so it exposes the vertex \((2,1)\). Crossing the horizontal wall in
direction space reverses just the choice for \((0,1)\) and exposes the
adjacent vertex \((2,2)\).

\section{Dimension ten by finite-field interpolation}\label{sec:field}

For a prime at which every set of normals keeps its rank, the value
\(\chi_{10}(p)\) counts ordered lists of ten residues with no nonempty
zero subset sum. I compute seven such values. The reduction in the size
of the enumeration comes from counting signs and possible last entries
together for a fixed unsigned prefix.

\subsection{Good reduction at the seven primes}\label{sec:reduction}

A prime is good if reduction modulo \(p\) preserves the ranks of all
subsets of normals. Call \(x\in\F_p^n\) zero-sum-free if
\(\sum_{i\in I}x_i\ne0\) for every nonempty \(I\subseteq\{1,\ldots,n\}\).
For a good prime, the finite-field method gives
\begin{equation}\label{eq:ff}
 \chi_n(p)=\#\{x\in\F_p^n:\ x\text{ is zero-sum-free}\}.
\end{equation}
Inclusion--exclusion assigns each set \(S\) of hyperplanes a term
\((-1)^{|S|}p^{n-\rank(S)}\). At a good prime these
exponents are the real intersection dimensions. Grouping by intersections
gives the characteristic polynomial \cite[Theorem~2.2]{athanasiadis}.
Chroman and Singhal used the zero-sum-free interpretation in their
dimension-nine calculation \cite[\S\S2--3]{chroman}.

\begin{lemma}\label{lem:good}
The primes \(269,277,281,293,307,311,313\) are good for \(\A_{10}\).
\end{lemma}
\begin{proof}
For a binary matrix \(B\) of order ten, form a sign matrix of order
eleven by bordering \(J-2B\) with a leading row and column of ones,
where \(J\) is the all-ones matrix. Subtracting the leading row from
all other rows gives determinant \((-2)^{10}\det B\).
The complete absolute determinant spectrum for sign matrices of order
eleven, normalized by \(2^{10}\), has maximum 320 and omits each
of the seven primes \cite[preprint, \S6, Table~2]{orrick}.
Since \(2\cdot269>320\), no nonzero determinant of a binary basis is
divisible by any of these primes. Every independent set of normals
extends to a basis, because the normals include the standard basis.
If a set has rank \(r\) over \(\Q\), all of its minors of order
\(r+1\) vanish over the integers. Thus reduction cannot increase its
rank. The basis extension gives the opposite inequality.
\end{proof}

\subsection{Counting zero-sum-free lists}\label{sec:count}

\subsubsection{A subset-sum identity}

For example take the unsigned prefix \((1,1)\) modulo five. Its subset
sums, including the empty sum, are \(0,1,1,2\). Exactly two residues occur
once. There are also two admissible sign choices, \((1,1)\) and
\((-1,-1)\). Each admits two final entries, \(1,2\) in the first case
and \(3,4\) in the second. Thus this prefix accounts for four ordered
three-entry lists. Reanchoring the empty subset explains this agreement
between multiplicities and sign choices in any dimension.

Fix an odd prime \(p\). Prefixes with a zero coordinate cannot occur in
a zero-sum-free list. For each pair \(\{v,-v\}\) of nonzero residues,
fix one representative, and let \(w=(w_1,\ldots,w_9)\) be an ordered
prefix of representatives. For \(I\subseteq[9]=\{1,\ldots,9\}\)
write \(s_I=\sum_{i\in I}w_i\). Let \(C(w)\) be the missing residues of
the multiset \((s_I)_{I\subseteq[9]}\) and \(U(w)\) those attained
exactly once. Write \(c=|C|\) and \(u=|U|\). For \(J\subseteq[9]\), change
the signs in \(J\). The sum indexed by \(I\) in the new prefix is
\(s_{I\mathbin{\triangle}J}-s_J\), where \(\triangle\) is symmetric
difference. The new prefix is zero-sum-free precisely when the original
sum \(s_J\) occurs just once. Thus there are \(u\) good sign choices.
Distinct sign choices give distinct lists because \(w_i\ne-w_i\) for
every \(i\). For each good signed prefix, the last coordinate can be any of the \(c\)
residues outside the negatives of its subset sums. The sign change
translates the multiset of sums, so \(c\) is the same for all sign choices.
It follows that an unsigned prefix multiset with multiplicities
\(m_1,\ldots,m_s\) contributes
\begin{equation}\label{eq:weight}
 \frac{9!}{\prod_i m_i!}\,u(w)c(w)
\end{equation}
to the count in \eqref{eq:ff}. The multinomial counts orders and the
singleton factor already counts signs.

\subsubsection{Cyclic gaps and orbit weights}

Put \(h=(p-1)/2\). The unsigned nonzero magnitudes form the cyclic
group \(\F_p^\times/\{\pm1\}\) of order \(h\). Take discrete logarithms
in this group. Multiplying by a common nonzero scalar translates all
logs. Scalar multiplication permutes the residues and hence preserves
\(u\) and \(c\). Choosing the prescribed signed representatives afterward
can flip individual signs, which translates the subset sums by the
identity above and again preserves \(u\) and \(c\). For each support of \(s\) distinct
magnitudes, place its multiplicities in their cyclic order. Anchor
immediately before a smallest gap and translate the anchor to log zero.
The result is a list of positive gaps summing to \(h\), including the
closing gap. The multiplicities travel with their support points.

If \(k\) gaps are smallest and the decorated support has stabilizer
of size \(t\), its orbit contains \(h/t\) translates. It contributes
\(k/t\) distinct normalized lists, since the stabilizer acts freely on
the \(k\) anchors. Give each such list weight \(h/k\), multiplied by
\eqref{eq:weight}. The resulting sum counts the whole orbit, including
when there are ties or periodic supports. The implementation multiplies
the weights by \(\operatorname{lcm}(1,\ldots,9)=2520\) to use integer
arithmetic.

\subsubsection{Bitsets and pruning}

The initial sets for the empty prefix are \(C=\F_p\setminus\{0\}\)
and \(U=\{0\}\). Appending a representative \(v\) gives
\begin{equation}\label{eq:bitsets}
 C'=C\cap(C+v),\qquad
 U'=(U\cap(C+v))\ \dot\cup\ ((U+v)\cap C).
\end{equation}
Each new residue multiplicity is the sum of its old value and its
shifted value. It is zero if both terms vanish and one if exactly one
term is one and the other vanishes. This proves \eqref{eq:bitsets}.
Complementing a subset of the current prefix reflects its sum in the
sense \(x\mapsto \sum_i w_i-x\). That reflection preserves \(C\) and
\(U\). Together with translation by \(v\) it exchanges the two
singleton terms in \eqref{eq:bitsets}. The last prefix update therefore
uses one rotated bitset to obtain both \(|C'|\) and
\(|U'|=2|U\cap(C+v)|\).

If \(U\) is empty it stays empty. If there are \(\ell\) prefix coordinates
left and \(|C|\le\ell\), the branch also contributes zero. Indeed,
for \(v\ne0\) a set invariant under translation by \(v\) over \(\F_p\)
is empty or the entire field. The missing set is proper because the
empty subset represents zero. Each update therefore removes at least
one missing residue until the set is empty.

The worker stores \(C\) and \(U\) in limbs of 64 bits. To read residue
\(x\) after translation by \(v\), it reads bit \(p-v+x\) from two
consecutive copies of the \(p\) bits. In both updates, each translated
mask is intersected with an old mask, so the padding bits stay zero.
For \(p\le383\), put \(h=(p-1)/2\le191\). Disjointness of \(U\) and
\(C\) gives \(uc\le\lfloor p^2/4\rfloor\). The total scaled score is
bounded by \(2520h^9\lfloor p^2/4\rfloor<2^{96}\), since the total scaled
unsigned prefix mass is \(2520h^9\). All shard scores and masses use
128-bit integers. A leaf summand is bounded by
\(2520\lfloor p^2/4\rfloor<2^{27}\), and accumulation over at most
\(h\) candidate gaps is bounded by \(2^{35}\). Multinomial weights and
their sum are at most \(9^9<2^{29}\). A gap-composition counter for a
fixed sum and number of gaps counts at most \(\binom{190}{8}<2^{47}\)
compositions. The code accumulates the unweighted tail in 64 bits. It casts the
multinomial to an unsigned 128-bit integer before multiplying it by the
group order and the tail. In the independent mass calculation it casts
the composition count before multiplying by the group order and the sum
of multinomial weights.

\subsection{The first three support sizes}\label{sec:small}

Write \(N_s(p)\) for the contribution of prefixes with \(s\) distinct
unsigned magnitudes. For the three smallest support sizes, the following
formulas apply to primes in the indicated ranges.
\begin{align}
 N_1(p)&=(p-1)(p-10) &&(p>9), \label{eq:n1}\\
 N_2(p)&=(p-1)(255p^2-11{,}118p+134{,}472) &&(p>162), \label{eq:n2}\\
 N_3(p)&=(p-1)(3{,}025p^3-297{,}286p^2
                  +10{,}741{,}061p-139{,}970{,}738) &&(p>108). \label{eq:n3}
\end{align}
For \(s=1\), the nine entries must all have the same sign. Once the
common value is fixed, there are ten distinct subset sums for \(p>9\).
This proves \eqref{eq:n1}.

For \(s=2\), normalize one distinguished magnitude to one and write
the second as \(t\) up to sign. Each unnormalized decorated support
has two choices of distinguished magnitude, and there are \(h\)
possible scalings for each normalized pair. This gives a weight \(h/2\).
Take \(j\) copies of one and \(k=9-j\) copies of \(t\). The subset sums
are \(i+bt\), with \(0\le i\le j\), \(0\le b\le k\), and grid
multiplicity \(\binom ji\binom kb\). For \(p>162\) all grid values are
distinct except when the class of \(t\) equals a reduced ratio \(a/b\ne1\)
with \(1\le a\le j\) and \(1\le b\le k\). To see this, subtract one grid entry from another. Each ratio lies in a distinct class because the
cross-sums and cross-differences have absolute value at most 162.
The distinct-grid case contributes \(4(p-G)\) with \(G=(j+1)(k+1)\).
For an exceptional ratio, the integer grid \(bi+ad\), with
\(0\le i\le j\) and \(0\le d\le k\), determines the numbers
\(u_{a,b}\) and \(o_{a,b}\) of singleton and occupied residues. Its
values lie within an interval of length at most 162. If \(E_{j,k}\)
is the set of exceptional ratios, summing gives
\[
 \frac h2\sum_{j=1}^{8}\binom9j
 \left[
   4(h-1-|E_{j,k}|)(p-G)
   +\sum_{a/b\in E_{j,k}}u_{a,b}(p-o_{a,b})
 \right].
\]
The finite grid sum expands to \eqref{eq:n2}. The supplement
reproduces its coefficients from the grid multiplicities.

For \(s=3\), partition the nine labeled positions into three nonempty
blocks with sizes \(a,b,c\), ordered by their least elements. All
entries within a block must equal the same signed value since opposite
values would give a zero-sum pair. Use one variable per block and one
for the last coordinate. The subset-sum normals are all nonzero tuples
\((i,j,k,\epsilon)\) with \(0\le i\le a\), \(0\le j\le b\),
\(0\le k\le c\), and \(\epsilon\in\{0,1\}\). They include all four
unit normals.
Require the first three variables to be pairwise distinct up to sign
by adding the normals \(e_i-e_j\) and \(e_i+e_j\) for
\(1\le i<j\le3\). The sum rows already fit the nonnegative bounds.
This gives one central rank-four arrangement per partition, whose
complement counts precisely the assignments inducing that partition.

Every nonzero minor of this arrangement has absolute value at most
108. To see this, let \(d\) be the number of difference rows in the
minor. These rows have rank at most two even before restriction to
the minor's columns, so \(d\le2\). Expanding each difference into two
signed unit rows leaves at most \(2^d\) subdeterminants of order at
most \(4-d\). Dividing their columns by the applicable bounds leaves
entries in \([0,1]\) and a prefactor at most \(abc\le27\).
Multilinearity bounds the absolute determinant on the unit cube by
its maximum on binary matrices. The maxima in orders at most
four, three, and two are bounded by \(3,2,1\), respectively, by bordering
with a sign row and column as in Lemma~\ref{lem:good} and using
Hadamard's inequality. The resulting bounds are \(81,108,108\).
The same conclusion holds for an empty subdeterminant, with determinant
one. For \(p>108\), every nonzero minor remains nonzero and zero minors
remain zero. This preserves the rank of every subset of the normals.

There are \(\left\{\begin{smallmatrix}9\\3\end{smallmatrix}\right\}=3025\)
partitions. Each block polynomial is monic of degree four and has a
root at one by centrality and nonemptiness. Their sum is consequently
\((p-1)\) times a cubic with leading coefficient \(3025\). The three
remaining coefficients are determined by the exact counts
\[
\begin{array}{r@{\quad}r}
 p & N_3(p)\\
 269 & 10{,}752{,}003{,}796{,}200\\
 277 & 12{,}231{,}766{,}065{,}240\\
 281 & 13{,}026{,}465{,}642{,}960 .
\end{array}
\]
The resulting \eqref{eq:n3} also agrees with direct counts at the
four other production primes and at \(109\) and \(127\). The supplement
repeats these evaluations by enumerating supports with a distinguished
magnitude normalized to one, with weight \(h/3\). A second implementation
uses the signed block variables directly. It fixes the first signed value
to one by common scaling, tests the subset-sum grid for a nonempty zero,
and counts last coordinates by the number of residues missing from the
grid. Each normalized assignment represents \(p-1\) choices of scale.

The supplement also derives \eqref{eq:n1}--\eqref{eq:n3} directly over
\(\Q\). For each block-size profile it enumerates the proper flats of the
normal matroid. Primitive integer exterior products identify the spans of
pairs and triples of normals. The M\"obius recursion gives each proper
flat's contribution, and the root at one determines the constant term.
Weighting the resulting polynomial by the number of labeled partitions
of each profile recovers the three displayed formulas.

\subsection{Interpolation and checks}\label{sec:interpolation}

Monicity, the number of hyperplanes, the rank-two and rank-three formulas
of K\"uhne \cite[Theorem~1.5]{kuhne}, and the rank-four formula of
Chroman and Singhal \cite[Theorem~1.4]{chroman} give the coefficients
of \(q^{10},\dots,q^6\) as
\(1,-1023,494252,-146701445,29305672220\). Since the arrangement is
nonempty and central, \(\chi_{10}(1)=0\), also directly from
inclusion--exclusion at \(q=1\). Divide the polynomial by \(q-1\)
and subtract the five leading terms of the quotient, which are fixed
by the known coefficients. The remainder has degree at most four.
At each of the first five primes in Table~\ref{tab:fields},
\(\chi_{10}(p)/(p-1)\) gives one value of the quotient. Interpolating
the remainder over the rationals and multiplying by \(q-1\) gives
Theorem~\ref{thm:main}.

\begin{table}[htbp]
\centering
\caption{Exact ten-dimensional evaluations. The first five rows determine
the polynomial using the published leading coefficients. The last column
gives the predictions from those five rows.}
\label{tab:fields}
\setlength{\tabcolsep}{5pt}
\small
\begin{tabular}{@{}rrrr@{}}
\toprule
Prime & Shards & Count & Held-out prediction\\
\midrule
269 & 316 & \(37{,}130{,}049{,}543{,}053{,}162{,}278{,}792\) & \\
277 & 371 & \(55{,}608{,}075{,}964{,}142{,}531{,}185{,}752\) & \\
281 & 406 & \(67{,}697{,}873{,}864{,}995{,}163{,}592{,}880\) & \\
293 & 516 & \(119{,}768{,}203{,}845{,}338{,}869{,}448{,}056\) & \\
307 & 687 & \(225{,}086{,}679{,}147{,}121{,}885{,}099{,}512\) & \\
311 & 748 & \(267{,}836{,}287{,}897{,}937{,}211{,}650{,}560\) &
 \(267{,}836{,}287{,}897{,}937{,}211{,}650{,}560\)\\
313 & 780 & \(291{,}869{,}904{,}339{,}553{,}952{,}061{,}936\) &
 \(291{,}869{,}904{,}339{,}553{,}952{,}061{,}936\)\\
\bottomrule
\end{tabular}
\end{table}

For supports of sizes four through nine, the production calculation
partitions the normalized gap lists by support size, minimum gap,
and intervals for the second and third gaps. For every shard, a
separate count of gap compositions determines the total scaled
weight before pruning. Summing these masses for a fixed support size
\(s\) must give
\[
 2520\binom{h}{s}s!\left\{\begin{matrix}9\\s\end{matrix}\right\}.
\]
The binomial chooses the support and the remaining factor counts
surjections from the nine labeled positions onto it. The checker
verifies the interval partition and mass calculation as well as the
recorded score bounds, integrality, and field receipt digests. This
independent mass calculation checks the partition of the inputs.
The values of the subset-sum scores come from the worker receipts. The
\(3{,}824\) accepted shards used \(37.03\) summed worker-hours. One slow
shard at each of \(293\) and \(313\) was replayed locally with the
same executable.

The two held-out primes test the reconstructed polynomial with new
field counts from the same production worker. The recorded predictions
agree with both measured field totals in Table~\ref{tab:fields}.

All seven evaluations also give a second route to uniqueness using only
the first three coefficients. The first two are \(1\) and \(-1023\).
A rank-two span of normals has an injective projection onto two
coordinates and therefore contains at most three nonzero binary
normals. If it contains three, their projections are \((1,0),(0,1)\),
and \((1,1)\). Injectivity implies that the third normal is the sum of
the first two, whose supports are disjoint. Conversely, each unordered
pair of nonzero normals with disjoint supports gives one such span.
A rank-two span containing \(k\) normals contributes \(k-1\) to the
unsigned rank-two Whitney number, by the M\"obius recursion. Counting
pairs gives the correct contribution for \(k=2\) and overcounts by one
for \(k=3\). Thus the coefficient of \(q^8\) is
\[
 \binom{1023}{2}-\frac{3^{10}-2\cdot2^{10}+1}{2}=494252.
\]
Two polynomials with these three leading coefficients differ in degree
at most seven. The seven good-prime values and the value at one force
their difference to vanish. The supplement reproduces the same
coefficients by Lagrange interpolation from these eight values.

Three narrow subdomains at \(269\), in
support sizes seven, eight, and nine, were also checked by testing
signed prefixes and counting their extensions directly. This
comparison shares the orbit weights with the production count.
Direct labeled enumeration gives \(10\) and \(792\) zero-sum-free
ten-coordinate lists over \(\F_{11}\) and \(\F_{13}\), respectively,
in agreement with the bitset worker. In dimension nine, field counts at
\(103,107,109,113,127\) reconstructed the published polynomial and the
count at \(131\) agreed with its prediction \cite[Theorem~1.3 and Table~1]{chroman}.
The ordered-basis enumeration in Section~\ref{sec:rankfive} gives the same middle coefficient
without any finite-field evaluation of \(\chi_{10}\).

\section{Computing the higher coefficients by marked contraction}\label{sec:marked}

The finite-field counts of Section~\ref{sec:interpolation} determine
\(\chi_{10}\) from its values. In dimension eleven I instead compute
the coefficients of ranks six through ten by summing M\"obius weights.
The same sum in dimension ten provides a comparison with interpolation
before the method is used in dimension eleven.

\subsection{Fixing a mark and averaging over its orbit}

Set \(d=n+1\) and let \(P_d=\{-1,1\}^d/\{v\sim-v\}\) be the
\(N=2^{d-1}\) projective sign vectors, with linear independence over
\(\Q\). Choose the representative of each point with last coordinate
one. Modulo the line of the all-ones point \(a\), the map
\(v\mapsto ((v_d-v_i)/2)_{i<d}\) identifies the remaining points with
the nonzero binary normals of \(\A_n\). Thus the matroid of \(\A_n\)
is the contraction of \(P_d\) by \(a\) \cite[Section~6.3]{bek}.
Its flats correspond to flats of \(P_d\) containing \(a\), with their
ranks decreased by one. A flat here consists of all ground-set points
in the span of one of its subsets.

Write \(m(H)=|\mu(\varnothing,H)|\) and
\(m_a(H)=|\mu(\{a\},H)|\) for the ordinary and marked weights of a
flat \(H\) containing \(a\). Signed coordinate changes act transitively
on \(P_d\), so every choice of mark gives the same polynomial. The
Whitney formula for coefficients therefore gives
\begin{equation}\label{eq:marked-average}
 b_j(\A_n)=\frac1N\sum_{\rank H=j+1}\sum_{a\in H}m_a(H).
\end{equation}
This average permits the use of coordinate symmetries that move the
mark while enumerating the flats.

\subsection{Passing a marked weight through a cover}

Write \(G\lessdot H\) when \(G\subset H\) and the ranks differ by one.
For \(a\in H\) and \(e\in H\setminus\{a\}\), Weisner's identity in
the interval \([\{a\},H]\), with the alternating signs of its M\"obius
function, gives
\[
 m_a(H)=\sum_{\substack{a\in G\lessdot H\\e\notin G}}m_a(G).
\]
Indeed, group the signed M\"obius sum by the join with
\(\operatorname{cl}\{a,e\}\). The sum over join classes below or equal
to any \(Y\) containing \(a,e\) is
\(\sum_{\{a\}\le F\le Y}\mu(\{a\},F)=0\), so each join class has
sum zero by inversion. The class with join \(H\) consists of \(H\)
and its coatoms containing \(a\) and missing \(e\).

Choose a set \(E(H)\subseteq H\) of at least two points and average over
\(e\in E(H)\setminus\{a\}\). For each incoming \(G\) containing
\(a\), its multiplier is
\begin{equation}\label{eq:marked-share}
 \frac{|E(H)\setminus G|}{|E(H)|-\mathbf{1}_{a\in E(H)}}.
\end{equation}
The ordinary weight satisfies the corresponding recurrence with
denominator \(|E(H)|\), by the identity in \([\varnothing,H]\).
For example, the four projective sign points of \(P_3\) have every
triple independent. Fix a mark \(a\) and take \(H=E(H)=P_3\).
Exactly three two-point coatoms contain \(a\), each with marked
weight one. Each misses two of the three eligible pivots, giving
\(m_a(P_3)=3(2/3)=2\), the constant term of the three-line
arrangement \(\A_2\).

The choice of \(E(H)\) depends only on the destination flat and
respects signed coordinate permutations. At a small coloop-free flat
the worker scores its points by their histograms of projective
Hamming distances to points of the flat, using a fixed order of the
distance shells. It takes all maximizers, adding the entire next class
if the maximum is unique. At a coloop-free flat with more than 48
points it uses the entire flat. The final step always uses the entire
flat. Marks with the same multiplier may be carried as a group.

A coloop \(e\) of \(H\) is a point whose deletion lowers rank.
When the worker selects a coloop, the coatom \(G=H\setminus\{e\}\)
suffices. The restriction to \(H\) is the direct sum of the
restriction to \(G\) and one coloop. The product rule for the M\"obius
function therefore gives
\[
 m(H)=m(G),\qquad m_a(H)=m_a(G)\ (a\in G),\qquad m_e(H)=m(G).
\]
Averaging these equalities over the selected coloops accounts for all
marks, including the one just added. This is why each chain carries
an ordinary weight alongside its marked weights.

As a check in low rank, the supplement enumerates all flats over the
rationals for \(P_4\), \(P_5\), and a one-point deletion of \(P_5\).
At all 3,597 pairs of a mark and a flat of rank at least two it compares
the summed contributions with direct interval M\"obius inversion.
For the two full configurations, contracting each possible mark gives
the same polynomials as direct enumeration of the binary normals in
dimensions three and four.

\subsection{Starting at rank seven}

I use the rank-seven catalogue and quotient enumeration of the
threshold-arrangement computation \cite{threshold-data}. The weights
carried on these flats now depend on a mark.
To start \eqref{eq:marked-average} at \(j=6\), write an ordered,
oriented basis of a rank-seven flat \(X\) as the rows of a \(7\)-by-\(d\)
sign matrix. The distinct projective columns form a spanning support
\(S\subseteq P_7\). Values on seven independent columns determine a
row combination. Test the 64 projective sign choices on those columns
and keep the choices whose remaining coordinates are also signs. The
result is a spanning restriction \(F\) of \(P_7\) isomorphic to \(X\).
Column orientations and repetitions preserve this restriction.
In the seed formula below, \(m_a(F)\) and \(m(F)\) are weights in
the lattice of the restriction \(P_7|F\), while \(W\) ranges over flats
of the full configuration \(P_7\).

All such roots use the lattice of the full
64-point configuration \(P_7\). Its 834,900 flats can be generated
by adjoining a point and taking linear closure at each rank. Starting
with \(u(P_7)=1\), downward inversion gives
\(u(W)=-\sum_{Y>W}u(Y)=\mu(W,P_7)\) at every proper flat. For each \(a\in F\) the starting weight is
\begin{equation}\label{eq:marked-seed}
 m_a(F)=\sum_{W\, :\, W\cap F=\{a\}}u(W).
\end{equation}
To see this, sum \((-1)^{|A|}\) over \(A\subseteq F\setminus\{a\}\)
for which \(A\cup\{a\}\) spans. This is the signed top weight of the
contraction, whose rank six gives positive sign. Replace the spanning
indicator by \(\sum_{W\supseteq A\cup\{a\}}u(W)\) and interchange the
sums. For each \(W\) containing \(a\), the inner alternating sum is one
exactly when \(W\cap F=\{a\}\), and zero otherwise. The analogous
empty-intersection sum gives the signed ordinary weight \(-m(F)\).
Direct contraction and lower M\"obius inversion also checked all 99
marked weights in a sample of 12 nontrivial roots.

For a support of size \(s\), let \(c_1,\ldots,c_s\) be the positive
column multiplicities, summing to \(d\), and let \(\beta(F)\) be the
number of unordered bases of \(F\). There are \(d!/\prod_i c_i!\)
placements and \(2^d\) column orientations. Each flat has
\(2^7 7!\beta(F)\) ordered oriented bases. If a group of equivalent
supports represents \(L\) labelled supports, the multiplier for its
marked sum, including the average in \eqref{eq:marked-average}, is
\begin{equation}\label{eq:marked-scale}
 \frac{2^d}{2^{d-1}2^7 7!}\,
 \frac{L}{\beta(F)}\frac{d!}{\prod_i c_i!}
 =\frac{1}{64\cdot7!}\,\frac{L}{\beta(F)}
       \frac{d!}{\prod_i c_i!}.
\end{equation}
The catalogue groups signed row-permutation orbits of supports.
Orbit sizes supply their labelled multiplicities. A second grouping chooses another basis of sign points in the
same row span. If its matrix of distinct columns agrees with the
representative after column signs and a permutation, this permutation
transports the multiplicities. Repeating each column the prescribed
number of times then gives the same root up to signed permutations in
the ambient space. Its marks and all extension chains are carried along,
so the labelled support counts of these cases add in \(L\). Before rank-deficient supports are discarded, the
catalogue checks the orbit counts by Burnside's lemma and the total
labelled counts against \(\binom{64}{s}\). In twelve coordinates the
resulting \(7{,}786{,}651\) grouped support and multiplicity cases
represent \(86{,}448{,}260\) spanning orbit and multiplicity cases.

\subsection{Quotient directions, reconstruction, and controls}

For each visited flat \(G\), project the points outside \(G\) to the
quotient by its span. Each occupied projective direction gives exactly
one cover, obtained by adjoining its entire fiber to \(G\). Successive
projections enumerate the required chains from rank seven to rank
eleven. The geometry uses the prime 1483. For a square sign minor of
order \(r\le12\), row subtraction gives divisibility of its determinant
by \(2^{r-1}\). Hadamard's inequality bounds the resulting absolute
quotient by \(r^{r/2}/2^{r-1}\le1458\). All ranks and hence the
quotient-direction tests agree with those over \(\Q\).

At a rank-ten flat \(W\) of size \(w\), write
\(D(W)=\sum_{a\in W}m_a(W)\). For a rank-eleven cover \(U\) of size
\(u\), the multiplier in \eqref{eq:marked-share} is \((u-w)/(u-1)\).
Accumulate the numerator by the two flat sizes,
\[
 I_{w,u}=\sum_{\substack{W\lessdot U,\ \rank W=10\\
                          |W|=w,\ |U|=u}}(u-w)D(W),
 \qquad b_{10}(\A_n)=\frac1N\sum_{w,u}\frac{I_{w,u}}{u-1}.
\]
Each exterior point of \(W\) determines exactly one cover of \(W\).
The reducer checks the row sums against
\((N-w)\sum_{\rank W=10,\,|W|=w}D(W)\), accumulated before the final
projection. These comparisons use the same overall scaling on both
sides.

In dimension eleven there is also a check on the total contribution
from \(u=1024\). Eleven independent coordinate projections on the span
of \(U\) identify its projective sign points with a subset of
\(P_{11}\). Equality in \(|U|\le 2^{10}\) requires the remaining
coordinate to be a linear form taking values \(\pm1\) on the entire
sign cube. Squaring the form and comparing the pairwise sign monomials
shows that it is a single coordinate up to sign. Thus the largest
flats are precisely the \(2\binom{12}{2}\) signed coordinate equalities.
Each mark lies on \(\binom{12}{2}\) of them, and contracting the mark
in any such flat gives the dimension-ten resonance matroid. The
normalized column must therefore contribute
\(66\,b_{10}(\A_{10})=1{,}124{,}948{,}806{,}006{,}342{,}423{,}260\).
The column sum agrees with this prediction from the finite-field polynomial.
The same comparison holds at each parent size \(w\).
In dimension ten the whole configuration \(P_{11}\) is the unique
rank-eleven flat. In dimension eleven each of the 132 maximal-size flats
is a copy of \(P_{11}\), so the unaveraged sum \(I_{w,1024}\) is 132 times
its dimension-ten value. Dividing by the number of marks in each
dimension gives the ratio \(132\cdot1024/2048=66\) for the normalized
rows. The recorded columns have the same 144 occupied rows and satisfy
this identity in all three residue fields.

All weighted sums are accumulated modulo
\(1{,}004{,}535{,}809\), \(754{,}974{,}721\), and
\(1{,}224{,}736{,}769\). The denominators in the cover recurrences
are at most \(N\), and \(\beta(F)\le\binom{64}{7}=621{,}216{,}192\),
so all divisions in \eqref{eq:marked-share} and
\eqref{eq:marked-scale} are valid in these fields. The no-broken-circuit
bound gives \(b_j(\A_n)\le\binom{2^n-1}{j}\) \cite{bjorner}. For
\(n\le11\) and \(j\le10\) this is at most \(\binom{2047}{10}\),
less than the product of the three primes. The residues of each
completed coefficient therefore determine it uniquely. For example,
the dimension-eleven output records
\((387568516,378568152,582775718)\) for the terminal sum in the displayed
prime order. The program has already included the orbit, multiplicity
and basis factors in these residues. Only the common denominator in
\eqref{eq:marked-scale} remains. Multiplication of the reported
\(b_{10}(\A_{11})\) by \(64\cdot7!=322560\) reproduces all three.

Both runs use 8,192 input parts. For each part and each support size,
the output is checked against the input inventory for the number of
groups, support orbits, labelled supports, multiplicity cases and
expanded orbit--multiplicity cases. The accepted records account for
20.29 CPU hours at \(n=10\) and 12,870.75 at \(n=11\). In each
dimension the marked sums determine \(b_6,\ldots,b_{10}\). The
assembly uses the known formulas through rank four
\cite{kuhne,chroman} and Theorem~\ref{thm:rankfive} at rank five.
At \(n=10\) all eleven assembled coefficients agree with the
finite-field polynomial. In particular its five highest-rank
coefficients were recovered by the marked sums independently of all
seven field evaluations. At \(n=11\), the remaining coefficient is
\(b_{11}=\sum_{j=0}^{10}(-1)^j b_j\) by \(\chi_{11}(1)=0\).

A further check of this last coefficient uses the sizes of the coatoms
instead of the root at one. For \(n=11\), let
\[
 D_u=\frac{\sum_w I_{w,u}}{N(u-1)}.
\]
This is the total weight of the resonance coatoms with \(u-1\) atoms. Indeed,
for a fixed mark their lifts are precisely the rank-eleven flats
of size \(u\) containing it. All marks have the same size distribution,
and contraction leaves one distinct atom for each other point.
In the 2,047-atom resonance matroid, the ordinary Weisner recurrence
at the top with all atoms eligible therefore gives
\begin{equation}\label{eq:marked-top-check}
 b_{11}(\A_{11})=\sum_u D_u\,\frac{2048-u}{2047}.
\end{equation}
Since every fraction is at most one, this bounds \(b_{11}\) by \(\sum_u D_u=b_{10}\),
so the same three primes suffice for its reconstruction.
In the prime order above, \eqref{eq:marked-top-check} gives the residues
\(973945206\), \(637751042\), and \(236995624\) on the saved incidence table.
Their lift is \(1{,}287{,}930{,}715{,}373{,}093{,}092{,}705{,}789\),
the same unsigned constant term obtained from \(\chi_{11}(1)=0\).
The two evaluations share the marked traversal and differ in this final
reconstruction.

\section{The fifth Whitney number in every dimension}\label{sec:rankfive}

To complete the marked computation at low rank, it remains to give the
rank-five formula used in both dimensions. The same argument determines
this coefficient for every \(n\). A basis of a rank-five
flat gives a binary matrix with five rows. However many coordinates the
ambient space has, a column of that matrix has only 31 possible nonzero
values. Grouping coordinate positions that have equal columns is what
makes a formula in arbitrary dimension possible.

\begin{theorem}\label{thm:rankfive}
For every \(n\geq1\),
\[
  b_5(\A_n)=\sum_{k=6}^{32} c_{5,k}\St{n+1}{k},
\]
where, writing \((a)_j=a(a-1)\cdots(a-j+1)\) and \((a)_0=1\),
\[
 c_{5,k}=\frac1{5760}\sum_{m=k}^{32} A_m(m-1)_{k-1}.
\]
The nonzero integers \(A_m\) are given in Table~\ref{tab:coefficients}.
Equivalently, \(b_5(\A_n)=\frac1{5760}\sum_{m=1}^{32} A_m m^n\).
In particular,
\(b_5(\A_{10})=4{,}069{,}629{,}234{,}363\) and
\(b_5(\A_{11})=159{,}393{,}447{,}216{,}674\).
\end{theorem}

\begin{table}[htbp]
\centering
\caption{The power coefficients for the fifth Whitney number, multiplied by 5760.
Every omitted coefficient is zero.}
\label{tab:coefficients}
\begin{tabular}{rr@{\qquad}rr@{\qquad}rr}
\toprule
\(m\) & \(A_m\) & \(m\) & \(A_m\) & \(m\) & \(A_m\) \\
\midrule
1 & 8140 & 8 & 248180 & 15 & -17040 \\
2 & -45980 & 9 & -131265 & 16 & -10560 \\
3 & 130320 & 10 & 131425 & 17 & 255 \\
4 & -230080 & 11 & -179652 & 18 & 4905 \\
5 & 225930 & 12 & 81372 & 20 & 1840 \\
6 & -26538 & 13 & 11700 & 24 & -840 \\
7 & -216580 & 14 & 14420 & 32 & 48 \\
\bottomrule
\end{tabular}
\end{table}

For \(n\geq5\), the signed coefficient of \(q^{n-5}\) is \(-b_5(\A_n)\).
The sum vanishes for \(n<5\).

\subsection{A finite sum for each Stirling coefficient}

Let \(d\geq1\) and \(U=\{0,1\}^d\setminus\{0\}\). For a spanning support
\(S\subseteq U\), define
\[
  P(S)=\{\alpha\in\Q^d : u^{\mathsf T}\alpha\in\{0,1\}\text{ for every }u\in S\},
  \qquad
  w(S)=\frac{|\mu(S)|}{B_{\mathrm{ord}}(S)}.
\]
Here \(\mu(S)\) is the bottom-to-top M\"obius number of the lattice of flats of
the linear matroid on \(P(S)\setminus\{0\}\), and \(B_{\mathrm{ord}}(S)\) is
the number of ordered bases of that matroid. Putting any \(d\) independent vectors of
\(S\) into the rows of \(Q\) gives an invertible pivot matrix. Under this change,
\(\alpha\mapsto Q\alpha\) maps \(P(S)\) injectively into \(\{0,1\}^d\).
The coordinate vectors belong to \(P(S)\), so its nonzero vectors span
\(\Q^d\).

\begin{lemma}\label{lem:support}
For \(d+1\leq k\leq 2^d\), the coefficient of \(\St{n+1}{k}\) is
\begin{equation}\label{eq:support}
  c_{d,k}=(k-1)!
   \sum_{\substack{S\subseteq U,\ |S|=k-1\\\spanof(S)=\Q^d}} w(S).
\end{equation}
It is a nonnegative integer and satisfies
\[
  c_{d,k}\leq\frac{(2^d-1)_{k-1}}{d!},
  \qquad (a)_j=a(a-1)\cdots(a-j+1),\quad (a)_0=1 .
\]
\end{lemma}

\begin{proof}
The matroid of the arrangement has the nonzero binary normals in dimension
\(n\) as its ground set. For each rank-\(d\) flat, write an ordered basis
of its normals as the rows of a matrix \(M\), and let \(S\) be the
nonzero column support of \(M\). It spans \(\Q^d\) because \(M\) has full
row rank. The map \(\alpha\mapsto\alpha^{\mathsf T}M\) is injective and
identifies \(P(S)\setminus\{0\}\) with all the normals in the flat. It
preserves dependencies. In particular, \(B_{\mathrm{ord}}(S)\) counts
the ordered bases of the flat. Summing \(w(S)\) over these matrices
counts each flat with its absolute M\"obius weight. These are precisely
the terms of \(b_d(\A_n)\).

Adjoin a zero column at coordinate \(n+1\). Equality of columns now gives a
partition of \([n+1]\), with the block containing \(n+1\) assigned to zero.
An invertible change of row basis preserves this partition. Thus every
flat contributing to a fixed partition contributes through all of its
ordered bases, and its combined weight is the integer \(|\mu(S)|\).
For a fixed partition with \(k\) blocks, a spanning \(S\) of size \(k-1\)
can be assigned bijectively to its other blocks in \((k-1)!\) ways.
Every such assignment yields one matrix with that partition. The total
weight over the assignments is \eqref{eq:support}, which depends only on \(k\). Summing over the
\(\St{n+1}{k}\) possible partitions gives the Stirling expansion. The
usable values of \(k\) satisfy \(d\leq k-1\leq 2^d-1\).

The broken-circuit theorem gives \(|\mu(S)|\) as the number of unordered
bases containing no broken circuit \cite[Proposition~7.4.5]{bjorner}.
Here a broken circuit is obtained by deleting the least element of a
circuit in a fixed total order. Hence \(w(S)\leq1/d!\).
The number of assignments to the nonzero blocks is at most
\((2^d-1)_{k-1}\), which proves the bound.
\end{proof}

For dense supports the upper bound is attained, which gives a direct
check on the largest coefficients.

\begin{corollary}\label{cor:dense}
Let \(d\geq2\) and \(d+1\leq k\leq2^d\). If \(k>2^d-2^{d-2}\), then
\[
  c_{d,k}=\frac{(2^d-1)_{k-1}}{d!}.
\]
\end{corollary}
\begin{proof}
Take any \(S\subseteq U\) of size \(k-1\). The complement of
\(S\cup\{0\}\) in the cube has size \(2^d-k<2^{d-2}\).
A proper linear subspace meets at most half the cube. A nonzero
linear equation has at most one solution on each pair of vertices
that differ only in a coordinate with nonzero coefficient. Thus \(S\) spans.

For \(\alpha\in P(S)\), the polynomial
\(f(u)=(u^{\mathsf T}\alpha)(u^{\mathsf T}\alpha-1)\) vanishes on
\(S\cup\{0\}\). Replacing each \(u_i^2\) by \(u_i\) leaves its values
on the cube unchanged. A nonzero multilinear polynomial of degree \(r\)
is nonzero on at least \(2^{d-r}\) vertices. Indeed, choose a degree-\(r\)
monomial and fix all variables outside it. Its coefficient survives
every such restriction, and a nonzero multilinear polynomial cannot
vanish on its entire binary cube, since its coefficients are recovered
by inclusion--exclusion from its values there.
Here \(r\leq2\), so the multilinearization of \(f\) must vanish identically.
Evaluation at singletons gives \(\alpha_i\in\{0,1\}\), and evaluation
at pairs shows that at most one coordinate equals one.
Thus \(P(S)=\{0,e_1,\ldots,e_d\}\). Its nonzero vectors form a basis,
so \(|\mu(S)|=1\) and \(B_{\mathrm{ord}}(S)=d!\).
All \(\binom{2^d-1}{k-1}\) supports have this weight in~\eqref{eq:support}.
\end{proof}

At rank five Corollary~\ref{cor:dense} determines the eight coefficients
with \(25\leq k\leq32\) without either enumeration below.

\subsection{Direct enumeration by greedy bases}\label{sec:direct}

Order \(U\) by the integer encodings of its vectors. A spanning support
has a unique greedy basis \(u_1<\cdots<u_d\), obtained by scanning its
vectors in this order and keeping each vector that increases the rank.
For a prescribed increasing basis, a vector outside it is optional precisely
when it lies in the span of those prescribed basis vectors that precede
it. Indeed, selecting such a vector leaves the greedy basis unchanged.
Selecting any other vector would add an undesired pivot. The independent
\(d\)-subsets of \(U\) therefore index disjoint families of spanning
supports, each formed by taking its prescribed basis and a subset of its
optional vectors.

In a family let \(Q\) have the prescribed vectors as rows. Start with
all nonzero \(y\in\{0,1\}^d\), which represent the candidates
\(\alpha=Q^{-1}y\). Including an optional \(u\) intersects this candidate
set with the condition \(u^{\mathsf T}Q^{-1}y\in\{0,1\}\).
The recursion branches on inclusion and exclusion. If an optional
column admits every remaining candidate at a node, it also admits every
candidate below that node. For \(j\) such columns grouped together, the
choices adding \(i\) columns have multiplicity \(\binom ji\).
The implementation checks the total multiplicity at every support size
against the sum of the unrestricted binomial counts over all prescribed
bases.

For each surviving set \(T\) of candidates \(y\), enumerate its unordered
bases. If \(I\subseteq T\) is a basis and \(y\in T\setminus I\), the
fundamental circuit of \(y\) in \(I\cup\{y\}\) contains \(y\) and precisely
the members of \(I\) with nonzero coefficients in its basis expansion.
The basis \(I\) is free of broken circuits exactly when no \(y\) is the
least member of its fundamental circuit. The implementation tabulates
the externally active points for each ambient basis once and tests for
intersection with \(T\). If \(a\) bases pass and \(b\) unordered bases are
present, Lemma~\ref{lem:support} gives a weight of \(a/(d!b)\).

For \(d\leq5\), these tests can use exact arithmetic in \(\F_{17}\).
For a binary square matrix of order \(r\), bordering the sign matrix
and applying Hadamard's inequality gives the determinant bound
\((r+1)^{(r+1)/2}/2^r\). For \(r\leq5\) this is strictly below \(7\),
so binary ranks and the dependence tests in the fundamental circuits
are preserved. To test an optional column, for \(e\in\{0,1\}\) use
\[
  \det\begin{pmatrix}Q&y\\u^{\mathsf T}&e\end{pmatrix}
  =\det(Q)(e-u^{\mathsf T}Q^{-1}y).
\]
This is a binary determinant of order at most six and its absolute
value is less than \(17\). Its vanishing in \(\F_{17}\) therefore
characterizes the required rational equality.

For support size \(s\), let \(H_s(a,b)\) be the number of spanning supports
with the indicated pair of basis counts. The direct certificate stores
these integer histograms. Its replay evaluates
\[
  c_{d,s+1}=\frac{s!}{d!}\sum_{a,b} H_s(a,b)\frac{a}{b}
\]
using exact rational arithmetic. At rank five, the sum of the histogram
counts is \(2{,}146{,}917{,}161\) and there are 128 distinct pairs
\((a,b)\). The rank-four calculation covers \(31{,}462\) spanning supports.

\subsection{Enumeration by closed supports}\label{sec:closed}

For \(\alpha\in\Q^d\), put
\(E(\alpha)=\{u\in U : u^{\mathsf T}\alpha\in\{0,1\}\}\).
The closure of a spanning support \(S\) is
\(C(S)=\bigcap_{\alpha\in P(S)}E(\alpha)\).
It satisfies \(P(C(S))=P(S)\), so \(w(S)\) is constant on the supports
with a given closure. All full-rank closed sets arise by intersecting
the masks \(E(\alpha)\) obtained from \(Q\alpha=y\), where \(Q\) has rows
from an independent \(d\)-subset of \(U\) and \(y\in\{0,1\}^d\).
Every generator is closed because its defining \(\alpha\) is compatible
with it. Conversely a spanning \(S\) contains some such pivot basis
\(Q\), so all of \(P(S)\) appears among the generated functionals.
The code tests compatibility with the integer adjugate of \(Q\).
Starting with \(U\), it takes intersections and retains those of full rank.
The rank restriction preserves every path to a full-rank intersection.

Let \(L\) be the lattice of spans of subsets of \(U\), ordered by inclusion,
and put \(h(W)=\mu_L(W,\Q^d)\) for \(W\in L\). Generate \(L\) by
successively adjoining independent vectors, storing each span by its
mask \(W\cap U\). The determinant bound in Section~\ref{sec:direct}
permits these binary rank tests in \(\F_7\). For a closed \(C\), choose a
pivot of \(C\) and put \(T=QP(C)\setminus\{0\}\). The pivot preserves
the local matroid. The signed sum over all subsets of \(T\cap W\) is
\(\mathbf 1_{T\cap W=\varnothing}\). Also, \(|T\cap W|^d\) counts
ordered \(d\)-tuples lying in \(W\). In each case, sorting the objects by
span and inverting at the top gives
\[
  \mu(C)=\sum_{\substack{W\in L\\T\cap W=\varnothing}}h(W),
  \qquad
  B_{\mathrm{ord}}(C)=\sum_{W\in L}h(W)|T\cap W|^d .
\]
For the first equality, the signed sum of spanning subsets is the
top M\"obius number by the Whitney subset formula. For the second,
a spanning \(d\)-tuple is an ordered basis.

On the poset of full-rank closed supports, compute \(\lambda\) via
\(w(C)=\sum_{D\supseteq C}\lambda(D)\), processing larger supports
first. In summing \(w(C(S))\) over full-rank matrices, the contribution
of \(\lambda(C)\) is then counted once for every spanning column sequence
from \(C\cup\{0\}\). Inversion over \(L\) counts these sequences by span,
giving
\begin{equation}\label{eq:powers}
  b_d(\A_n)=
  \sum_{\substack{C\text{ full-rank}\\ C\text{ closed}}}
  \lambda(C)\sum_{W\in L} h(W)\bigl(1+|C\cap W|\bigr)^n .
\end{equation}
The action of permuting the \(d\) coordinates preserves these sums.
The code enumerates orbit representatives. For a representative \(C\),
the recursion counts each orbit of strict supersets with multiplicity equal
to the number of its distinct labeled members that contain \(C\). The final sum multiplies each representative's
contribution by the size of its orbit. In ranks four and five there
are 399 and \(46{,}439\) closed-support orbits and 117 and \(1{,}788\)
members of \(L\), respectively.

Equation~\eqref{eq:powers} gives a power expansion
\(\sum_{m=1}^{2^d}a_m m^n\). Since
\(m^n=\sum_{k=1}^{m}(m-1)_{k-1}\St{n+1}{k}\), the Stirling coefficient
is \(\sum_{m=k}^{2^d}(m-1)_{k-1}a_m\).
The identity counts assignments to \(m\) colors with a fixed color
for the block of the extra label. The Stirling expansion is unique,
as the matrix of evaluations at successive \(n\) is triangular with
unit diagonal.

The only divisions needed to form the weights and perform the two
inversions are by ordered-basis counts \(B_{\mathrm{ord}}\). Each count is
at most \(31^5\) for \(d\leq5\), so it is invertible modulo each of the
following primes. The program computes
the power coefficients modulo the four primes \(2^{61}-a\) with
\(a\in\{1,31,45,229\}\). The verifier checks their primality using
factorizations of \(p-1\) and witnesses of order \(p-1\). It converts
to Stirling residues and uses the first two primes to recover the integer
vector. This lift is unique because Lemma~\ref{lem:support} gives
\(0\leq c_{5,k}\leq31!/120<2^{106}\), and the product of the two
primes exceeds \(2^{106}\). The other two primes check every lifted entry.

\subsection{Checks in fixed dimension and comparison with asymptotics}

The two programs use the ordered-basis reduction of Lemma~\ref{lem:support}.
They compute its weights by different algorithms, and neither uses the
dimension-ten field totals. Both reproduce all twelve Stirling coefficients
obtained by converting the rank-four power formula of Chroman and Singhal
\cite[Theorem~1.4]{chroman}. At rank five they agree on all 27 entries.
Evaluating the vector in dimensions five through nine gives
\(3485\), \(510524\), \(37769977\), \(2076831708\), and \(96834110730\),
in agreement with the polynomials tabulated in \cite[Table~2]{chroman}.
The first three values here come from the earlier polynomials of
Kamiya, Takemura, and Terao \cite[Lemma~5.3]{kamiya}.
The leading-term estimate of Zuev and Bludov
\cite[Theorem~22]{zuev} specializes to
\[
  b_5(\A_n)=\frac{32^n}{120}-\frac{7}{48}24^n+O(23^n).
\]
In the finite power expansion this fixes the coefficients at bases
24 through 32, and therefore fixes the nine Stirling entries at
\(24\leq k\leq32\). The two computed vectors agree with those values. For \(25\leq k\leq32\),
Corollary~\ref{cor:dense} also gives the common value directly.

The next surviving base in Table~\ref{tab:coefficients} is 20. Thus the
exact formula gives the refinement
\[
 b_5(\A_n)=\frac{32^n}{120}-\frac7{48}24^n+\frac{23}{72}20^n+O(18^n).
\]
The coefficient \(23/72\) comes from \(A_{20}=1840\), and the largest
remaining base in the finite expansion is 18.

\section{Specifying a threshold function}\label{sec:teaching}

A Boolean threshold function on \(n\) inputs is the sign pattern of
\(\theta+w\cdot x\) as \(x\) ranges over \(\{0,1\}^n\). Because the domain
is finite, the bias can be perturbed to give a strict representation on
both output classes. The sign patterns therefore correspond to chambers
of the arrangement with hyperplanes \(L_x=\{(\theta,w):\theta+w\cdot x=0\}\).
Write \(T(n)\) for their number. The specification number of a function
is the least size of a labeled sample that uniquely identifies it among
threshold functions on those \(n\) inputs.

The specification number of the function represented by a chamber equals
the number of facets of that chamber \cite[Theorem~3.3]{anthony}.
Across a point in the relative interior of a facet that avoids all
other hyperplanes, the neighboring chamber differs on just the input
that indexes that facet. Every specifying sample must therefore include
that input. Conversely, intersecting the open halfspaces selected by
the facet labels gives the chamber, so those labels suffice. Input coordinate reflections act
transitively on the cube vertices and send \(L_x\) to \(L_0\). Restriction
to \(L_0\), where \(\theta=0\), gives \(\A_n\) in the \(w\)-coordinates.
Each chamber of the restriction gives one facet incident to two
chambers of the threshold arrangement. Summing these incidences over
the \(2^n\) choices of \(x\) gives mean specification number
\(2^{n+1}R(n)/T(n)\) \cite[Corollary~5.3]{anthony}. The underlying
incidence identity also appears in Gutekunst, M\'esz\'aros, and
Petersen \cite[Remark~6]{gmp}.
\begin{corollary}\label{cor:teaching}
For a uniformly chosen Boolean threshold function on \(n\) labeled
inputs, the mean specification numbers in dimensions ten and eleven are
\[
 \begin{aligned}
 n=10:\quad&
 \frac{36{,}923{,}316{,}206{,}157{,}602{,}603{,}008}
      {2{,}364{,}330{,}458{,}638{,}009{,}923{,}359}
 \approx15.61681704,\\[3pt]
 n=11:\quad&
 \frac{1{,}361{,}190{,}829{,}150{,}935{,}124{,}128{,}006{,}144}
      {78{,}259{,}245{,}983{,}760{,}035{,}750{,}654{,}167}
 \approx17.39335477.
 \end{aligned}
\]
\end{corollary}
\begin{proof}
Substitute the chamber counts from Theorems~\ref{thm:main}
and~\ref{thm:eleven} into \(2^{n+1}R(n)/T(n)\).
The denominators use \(T(10)=4{,}728{,}660{,}917{,}276{,}019{,}846{,}718\)
from Gowda's cofactor enumeration \cite{gowda} and
\(T(11)=626{,}073{,}967{,}870{,}080{,}286{,}005{,}233{,}336\)
from the companion threshold enumeration \cite{threshold-data}.
\end{proof}

\section*{Supplementary information}
\noindent\textbf{Computational supplement (Online Resource 1).}
The arXiv source includes the supplement as \texttt{anc/resonance-replay.zip}.
The field-count replay reconstructs
\(\chi_{10}\) from the seven field totals and checks the signed-prefix
calculation on smaller domains. The rank-five replay recovers all
27 Stirling coefficients from both enumerations and checks the eight
dense-support coefficients of Corollary~\ref{cor:dense}.
A separate small-lattice check compares the marked recurrence with exact
M\"obius inversion. For the two full marked computations, the compact
replay reconstructs the high-rank coefficients from the aggregated
modular sums and checks the margins and the maximal-flat contribution.
The resource includes the worker inputs and instructions for regenerating
the underlying contributions.

\section*{Data and code availability}
The field-count programs, all 3,824 field receipts and both rank-five
certificates are available in Online Resource~1 and in the versioned
repository \cite{data}. Online Resource~1 also contains the records
and instructions for reconstructing the marked results. The companion
threshold computation supplies the underlying rank-seven input catalog
\cite{threshold-data}.

\section*{Statements and Declarations}
\noindent\textbf{Funding.} Synopsys provided computing resources. I received no monetary funding for this work.\par
\noindent\textbf{Competing interests.} I report no other competing interests.\par
\noindent\textbf{AI use.} I used OpenAI Codex to assist with writing and testing the enumerators and replay scripts, developing and checking the marked-contraction computation and the argument of Corollary~\ref{cor:dense}, drafting and revising the manuscript, and preparing the TikZ code for Figure~\ref{fig:hexagon} from explicit coordinates. I take responsibility for the mathematics and the computational evidence.

\end{document}